\documentclass[11pt,letterpaper]{article}
\usepackage[T1]{fontenc}
\usepackage[utf8]{inputenc}
\usepackage[margin=1.13in,top=1.04in,bottom=1.02in]{geometry}
\usepackage{amsmath,amssymb,newtxtext,newtxmath,microtype}
\usepackage{xcolor,fancyhdr,titlesec,needspace}
\usepackage[unicode,hidelinks]{hyperref}
\newcommand{\PaperAuthors}{Marek Rychlik}
\hypersetup{pdfauthor={\PaperAuthors},pdftitle={Two Laurent polynomial obstructions at degrees (72,108)}}
\definecolor{ink}{HTML}{163C49}
\titleformat{\section}{\centering\Large\bfseries\color{ink}}{}{0pt}{}
\titleformat{\subsection}{\large\bfseries\color{ink}}{}{0pt}{}
\titleformat{\subsubsection}{\normalsize\bfseries}{}{0pt}{}
\titlespacing{\section}{0pt}{1pt}{5pt}
\titlespacing{\subsection}{0pt}{12pt plus 3pt}{4pt}
\titlespacing{\subsubsection}{0pt}{8pt}{2pt}
\newcommand{\tightlist}{\setlength{\itemsep}{1pt}\setlength{\parskip}{1pt}}
\begin{document}
\thispagestyle{plain}
\section{\texorpdfstring{Two Laurent polynomial obstructions at degrees
\((72,108)\)}{Two Laurent polynomial obstructions at degrees (72,108)}}\label{two-laurent-polynomial-obstructions-at-degrees-72108}

\begin{center}
{\large\PaperAuthors}\par
\smallskip
{\small 21 December 2026}
\end{center}

\noindent\textbf{Abstract.} We give a direct proof that two polynomials in two variables
over a field of characteristic zero, of total degrees 72 and 108, cannot have a nonzero
constant Jacobian. Comparing constant terms of a differential form on consecutive Newton
faces gives a divisibility condition. A short enumeration by hand then leaves two
possible initial corners. For each corner a monomial substitution produces a Laurent
polynomial pair. We compute the degree of the resultant of the derivatives with respect
to one variable and bound the sum of its orders at the finite points. In the two cases
the degrees are 209 and 175, whereas the respective upper bounds are 207 and 174. The
proof of the fixed-degree exclusion uses no prior classification of the possible Newton
polygons.

\Needspace{5\baselineskip}\subsection{1. The degree pair and the first
obstruction}\label{the-degree-pair-and-the-first-obstruction}

\noindent\textbf{Main theorem.} Let \(k\) be a field of characteristic zero. If \(p,q\in k[X,Y]\)
have total degrees \(72,108\), respectively, then \(p_Xq_Y-p_Yq_X\notin k^\times\).

The pair arises as the exception in the degree estimate of Guccione, Guccione,
Horruitiner and Valqui {[}1, Theorem 2.1{]}. Their two cases motivate our Laurent
hypotheses. Several authors have reported exclusions of this pair. Section 13
compares their methods with ours. Our contribution is a direct derivation of the
two faces and a common resultant argument that applies to both.

We may extend scalars to an algebraic closure \(K\) and interchange the outputs. The
proof has two parts. Sections 2--7 establish the two local obstructions. Sections 8--12
start from the ordinary degrees, derive the necessary Newton faces and apply the
obstructions. Readers interested in the reduction can go directly to Section 8 after
reading Theorem 1 and Proposition 4.

Set \([P,Q]_{t,s}=P_tQ_s-P_sQ_t\). Write \(\deg_t\) for the largest exponent of \(t\),
allowing negative powers. A plane Keller pair is a pair of polynomials whose Jacobian is
a nonzero constant. The factors \(t^2\) and \(t\) below arise after changes of
variables. The Newton polygons in Corollary 2 are convex hulls of exponent pairs
\((i,j)\) of monomials \(t^is^j\) with nonzero coefficient.

\noindent\textbf{Theorem 1.} There are no \(P,Q\in K[t,t^{-1}][s]\) satisfying
\([P,Q]_{t,s}=ct^2\), \(c\in K^\times\), and the following two conditions.

\begin{enumerate}
\def\labelenumi{\arabic{enumi}.}
\tightlist
\item
  As polynomials in \(s\) they have degrees 16 and 24, with respective leading
  coefficients \(t^8,t^{12}\).
\item
  Their largest \(t\)-exponents are 8 and 12, with \[
            [t^8]P=A(s)^2,\qquad [t^{12}]Q=A(s)^3,                 \tag{1}
  \] where \(A\) is monic of degree eight and is not a square in \(K[s]\).
\end{enumerate}

No lower bound on the \(t\)-exponents is prescribed. The nonsquare assumption says that
some root has odd multiplicity.

\noindent\textbf{Corollary 2.} Neither configuration of {[}1, Proposition 4.3{]} occurs. In
particular, put \[
 B_P=\{(0,0),(1,0),(8,14),(8,16)\},\qquad
 B_Q=\{(0,0),(2,1),(12,21),(12,24)\}.
\] The bracket \(ct^2\) is impossible for polynomial pairs whose Newton polygons, in
\((t,s)\) exponent order, are the convex hulls of the two sets in the same row of the
following table. \[
  \begin{array}{c|cc}
    & P & Q\\ \hline
   1 & B_P\cup\{(0,8)\} & B_Q\cup\{(0,12)\}\\
   2 & B_P & B_Q .
  \end{array}
\] Indeed, rescale both leading \(s\)-coefficients to be monic in \(t\). The coefficient
at \(t^{19}\) in the bracket yields \(2F G'=3F'G\) for \(F=[t^8]P\), \(G=[t^{12}]Q\).
Thus \(F^3=G^2\) by monicity. Since \(F\) has degree 16 and order 14 at zero, (1) holds
with \(A=s^7(s-\xi)\), \(\xi\ne0\).

\noindent\textbf{Idea of the proof of Theorem 1.} Over \(t\ne0\), the two \(s\)-derivatives have
no common zero and their degrees are constant. Hence \[
           \mathcal R(t)=\operatorname{Res}_s(P_s,Q_s)=c_1t^M,\qquad
           c_1\in K^\times,\quad M\in\mathbb Z .
\] At each end take the fifteen Puiseux roots \(s_i\) of \(P_s\), counted with
multiplicity. The product formula and the chain rule give \[
 \mathcal R(t)\ \propto\ t^{184}\prod_i Q_s(t,s_i),\qquad
 Q_s(t,s_i)\frac{d}{dt}P(t,s_i)=ct^2.                               \tag{2}
\] Here \(\propto\) denotes equality up to a nonzero constant, and \(184=8\cdot23\).
Compare Xu {[}3, Lemma 4.1{]}, who uses an inverse parameter. Guccione et al.~{[}4,
proof of Theorem 3.25{]} use the derivative resultant for a constant Jacobian. In our
coordinates the exponent \(M\) is unknown. At infinity we compute it from the critical
values of \(P\). At zero a corrected difference of powers controls the common zeros of
the reduced derivatives and bounds \(M\) above.

For the two specified polygons one may skip the general argument in Section 3 and the
exclusion of additional scales in Section 5. We indicate the shortcuts there.

\Needspace{5\baselineskip}\subsection{2. A corrected difference of powers}\label{a-corrected-difference-of-powers}

Start with \(C=Q^2-P^3\). Cancellation at the top gives \(\deg_t C\le23\). Throughout
the following reductions we retain \[
                           [P,C]=2ct^2 Q .                          \tag{3}
\] Consequently \(d=\deg_t C\ge7\), since the right side has degree 14 and the left side
has degree at most \(d+7\).

For \(d>7\) put \(D=[t^d]C\). The coefficient of \(t^{d+7}\) in (3) gives
\(4AD'-dA'D=0\). Thus \(D^4\) is proportional to \(A^d\). Taking orders at a root of odd
multiplicity shows \(4\mid d\). The only possibilities and the corresponding operations
are \[
\begin{array}{c|c|l}
 d&D&\text{replacement}\\\hline
20&\kappa A^5& Q\gets Q-\kappa P/2\\
16&\kappa A^4& P\gets P+\kappa/3\\
12&\kappa A^3& Q\gets Q-\kappa/2\\
8&\kappa A^2& C\gets C-\kappa P .
\end{array}
\] In the first three rows recompute \(C=Q^2-P^3\). Each operation cancels the displayed
leading coefficient, so the degree strictly decreases. The last row can occur only at
the end, so its coefficient is determined after the earlier changes to \(P,Q\). The
operations preserve (1), the leading \(s\)-coefficients and (2)--(3). In particular
adding a multiple of \(P\) to \(Q\) does not change \(Q_s\) at the roots of \(P_s\).

We arrive at \(C=Q^2-P^3-2aP\) for some \(a\in K\), with \(\deg_t C=7\). Taking
\(t^{14}\) in (3) and dividing by \(2A\) yields \[
               4AD'-7A'D=cA^2,\qquad D=[t^7]C .                    \tag{4}
\] At a root of \(A\) of multiplicity \(r\), write \(j\) for the order of \(D\). If
\(j\le r\), the leading multiplier \(4j-7r\) is nonzero and the left side has order
\(r+j-1<2r\). If \(j>r+1\), the left side has order greater than \(2r\). Thus \(j=r+1\).

There are at least two distinct roots of \(A\), so \(\deg D\ge10\). The term of degree
\(7+\deg D>16\) in (4) must cancel, forcing \(\deg D=14\). Now put \(b=\deg_s C\ge14\)
and \(L=[s^b]C\). The coefficient at \(s^{15+b}\) in (3) gives \(8bL-16tL'=0\). Thus
\(L\) is proportional to \(t^{b/2}\) and \(b/2\le7\). We have proved \[
        \deg_t C=7,\qquad \deg_s C=14,\qquad [s^{14}]C=\gamma t^7
        \quad(\gamma\ne0).                                         \tag{5}
\]

\Needspace{5\baselineskip}\subsection{3. The multiple root at infinity}\label{the-multiple-root-at-infinity}

For the polygons in Corollary 2, the entire conclusion of this section follows
immediately. The root at zero has multiplicity seven in \(A\), and on substituting
\(s=t^{-1/2}w\) the top terms of \(P,Q\) are \(tF(w),t^{3/2}G(w)\) of respective
\(w\)-degrees 14 and 21. Indeed \(2i-j\le2,3\) on the respective supports, with equality
at \((8,14),(12,21)\). The operations of Section 2 preserve these bounds. The
transformed bracket gives \(2FG'-3F'G=2c\). One may proceed to Section 4.

For Theorem 1, (4)--(5) show that \(A\) has at most six distinct roots. Fix any multiple
root \(\alpha\), of multiplicity \(r\) with \(2\le r\le7\). Put \(h=1/t\). In
\(t^{-8}P\) the coefficient of \((s-\alpha)^{2r}\) is a unit of \(K[[h]]\). Thus there
is a formal center \(\sigma(h)\) with \(\sigma(0)=\alpha\) at which the coefficient of
\((s-\sigma)^{2r-1}\) vanishes. This is the implicit function theorem applied to
\(\partial_s^{2r-1}(t^{-8}P)\).

Set \(s=\sigma(h)+t^{-p}w\) and increase \(p\) from zero to \[
          p_*=\frac{17}{5r-1},\qquad D_p=4-rp,\qquad E_p=7-(r+1)p .
\] For small positive \(p\) the highest powers of \(t\) in \(P,Q,C\) are
\(2D_p,3D_p,E_p\), respectively, with coefficients proportional to
\(w^{2r},w^{3r},w^{r+1}\). This follows from (1) and the exact order found in (4). For
each power of \(w\) only the largest exponent in its Laurent series coefficient matters,
so a first tie, if there is one, occurs at a rational \(p\).

Suppose the first tie occurs before \(p_*\). Write \(U,V,H\) for the three leading
polynomials at the tie. Their degrees are \(2r,3r,r+1\) since only smaller powers of
\(w\) can catch up. We have \(D_p>0\) and \(6D_p-E_p=17-(5r-1)p>0\). Hence \(V^2=U^3\)
and \(U=B^2,V=B^3\) for a polynomial \(B\) of degree \(r\). In the new variables (3)
reads \([P,C]_{t,w}=2ct^{2-p}Q\). The identity \(2D_p+E_p-1=2-p+3D_p\) yields \[
                  D_p B H'-E_p B'H=c B^2 .
\] Since \(E_p-D_p=3-p>0\), at every root of \(B\) of multiplicity \(m\) the order of
\(H\) is at least \(m+1\), by the same leading-term test as in (4). But \(\deg H=r+1\).
Thus \(B\) has just one root, and the missing term of degree \(2r-1\) in \(B^2\) places
it at zero. All three leading polynomials are monomials, contradicting a tie.

At \(p_*\) the leading polynomials \(F,G\) of \(P,Q\) still have degrees \(2r,3r\). Now
\(5D_{p_*}-1=2-p_*\), so the first bracket gives \[
                 D_{p_*}(2FG'-3F'G)=c .
\] In particular at least one of \(F,G\) has a nonzero constant term. The coefficient of
\(w^0\) before scaling has integral powers of \(t\), so the denominator of \(p_*\)
divides \(2r\) or \(3r\). For \(r=2,3,4,5,6,7\) the denominators are
\(9,14,19,24,29,2\), respectively. Only \(r=7\) is possible. Thus \(A\) has one
sevenfold root and one simple root. At the former the required scale is \(p_*=1/2\) and
\(D_{p_*}=1/2\).

\Needspace{5\baselineskip}\subsection{4. The exponent at infinity}\label{the-exponent-at-infinity}

We count roots of a polynomial over a Puiseux field with multiplicity. If the
coefficients have nonnegative order and the reduction is nonzero of degree \(e\),
exactly \(e\) roots are bounded. To see this, factor into linear factors and scale each
factor so its minimum coefficient order is zero. The product has nonzero reduction, so
the remaining scalar is a unit. Unbounded roots give constant factors after reduction
and bounded roots give linear factors.

At infinity the growth of a nonzero Puiseux series means its highest exponent of \(t\).
Near the sevenfold root use the coordinate from Section 3. After removing their leading
powers of \(t\), the polynomials \(P,Q\) reduce to \(F,G\) and \[
                      2FG'-3F'G=2c .
\] The reduction of \(t^{-1}P_w\) over \(K[[t^{-1/2}]]\) is \(F^\prime\). Thus there are
thirteen bounded roots of \(P_w\). At each, \(G'\) is nonzero after reduction. Since
\(Q_s=t^{1/2}Q_w\), the growth of \(Q_s\) is 2 on each branch.

Translate \(s\) by a constant so that \(A=s^7(s-\xi)\) and write \(f=t^{-8}P\),
\(g=t^{-12}Q\), \(h=1/t\). At \(h=0\) the polynomial \(f_s\) reduces to \(2AA'\), with
simple roots \(7\xi/8\) and \(\xi\) away from zero. Each lifts uniquely over \(K[[h]]\).
At the first lift \(P\) has growth 8, hence \(Q_s\) has growth \(-5\) by (2).

At the other lift \(\beta(h)\) put \(B=f(h,\beta(h))\). The quotient
\((f-B)/(s-\beta)^2\) is a unit of \(K[[h,s-\xi]]\). Taking its square root gives
\(f=u^2+B\) with \(u\equiv A\bmod h\). By (5), \[
             g^2-f^3=2ah^{16}f+h^{24}C(1/h,s)=O(h^{16}).
\] For \(L=u^3+\tfrac32uB\) this implies \[
            (g-L)(g+L)=\tfrac34u^2 B^2+B^3+O(h^{16}).
\] If \(\operatorname{ord}_h B=j<8\), then \(j>0\) and the first nonzero coefficient on
the right, at order \(2j\), is a nonzero scalar times \(A^2\). Work in the domain
\(K[[s-\xi]][[h]]\). The factor \(g+L\) has \(h\)-order zero since its constant
coefficient \(2A^3\) is nonzero, even though that coefficient is a nonunit in
\(K[[s-\xi]]\). The first nonzero coefficient on the left must therefore be divisible by
\(A^3\). This is impossible in \(K[[s-\xi]]\). Thus the critical value \(t^8 B(1/t)\) is
bounded. Its derivative is \(O(t^{-2})\) since the lift is unramified. This suffices for
a lower bound of 4 on the growth of \(Q_s\).

In fact equality holds. Write \(B_i=[h^i]B\). The exact terms hidden in \(O(h^{16})\) in
the product above are \(2ah^{16}(u^2+B)+h^{17}D(s)+O(h^{18})\). The coefficient at order
16 must be divisible by \(A^3\), forcing \((\tfrac34 B_8^2+2a)A^2=0\). The full term
proportional to \(h^{16}u^2\) therefore cancels. The coefficient at 17 must again be
divisible by \(A^3\). Dividing it by \(A^2\) and setting \(s=\xi\) gives \[
              \tfrac32 B_8 B_9+(D/A^2)(\xi)=0,\qquad
              (D/A^2)(\xi)=c/A'(\xi)
\] by (4). Thus \(B_9\ne0\). The critical value has a nonzero \(t^{-1}\) term, giving
growth exactly 4 for \(Q_s\).

These three groups exhaust the roots of \(P_s\). Formula (2) gives \[
                        M=184+13\cdot2-5+4=209 .                  \tag{6}
\]

\Needspace{5\baselineskip}\subsection{5. The possible scales at zero}\label{the-possible-scales-at-zero}

For the rest of the proof translate \(s\) by a Laurent polynomial in \(t\) to kill
\([s^{15}]P\). This is possible because \([s^{16}]P=t^8\). The translation preserves the
bracket, the resultant, the relation \(C=Q^2-P^3-2aP\), and all three leading
coefficients in \(s\). We no longer use the leading terms in \(t\).

Choose the smallest rational \(\ell\ge1/2\) such that each of \[
                t^{n(2\ell-1)}R(t,t^{-\ell}w),
           \qquad (R,n)=(P,8),(Q,12),(C,7),                         \tag{7}
\] has coefficients of nonnegative order at zero. A term \(t^i s^j\) requires
\(i-n+(2n-j)\ell\ge0\). The condition is automatic at \(j=2n\), and the remaining list
is finite.

Suppose \(\ell>1/2\) and write \(\delta=2\ell-1\). Let \(F,G,H\) be the three reductions
in (7). At least one has a term below its leading degree. Comparing lowest orders in
\([P,Q]_{t,w}=ct^{2-\ell}\) and \([P,C]_{t,w}=2ct^{2-\ell}Q\) gives \[
             8FG'-12F'G=0,\qquad 8FH'-7F'H=0 .
\] Indeed the candidate lowest orders \(-20\delta-1\) and \(-15\delta-1\) are strictly
below the respective right sides. Thus \(G^2=F^3\) and \(H^8=\gamma^8 F^7\). Unique
factorization and the missing coefficient of degree 15 give \[
     F=R_0^8,\qquad G=R_0^{12},\qquad H=\gamma R_0^7,\qquad
     R_0=w^2-d,\quad d\ne0 .
\] The term \(-8dw^{14}\) of \(F\) forces \(2\ell\) to be an integer by the equality in
(7).

\noindent\textbf{Shortcut for the two polygons.} In row 2 of Corollary 2 one has \(j\le2i\), so
the substitution with \(\ell=1/2\) is regular for \(P,Q\) and hence for \(C\). In row 1
the bounds \(j-i\le8,12\) show that \(\ell=1\) suffices for \(P,Q\). For \(C\) put
\(r=ts\) and write its leading term at zero as \(t^{-e}H_0(r)\) before centering. By
(5), \(e\ge7\) and \(\deg H_0\le e+7\). The leading term of \(P\) is \(t^{-8}F_0(r)\)
with \(\deg F_0=16\). Equation (3) gives \(8F_0H_0'=e F_0'H_0\), so
\(2e=\deg H_0\le e+7\). Hence \(e=7\). In either case the centering translation respects
the indicated bound, since the scaled polynomial in (7) is monic for \(P\) and the
translation in \(w\) is integral. Thus \(\ell=1/2\) or \(1\), and one may proceed to
Section 6.

\Needspace{5\baselineskip}\subsubsection{Exclusion of larger scales in the Laurent
case}\label{exclusion-of-larger-scales-in-the-laurent-case}

Assume \(\ell>1\). Write \(t=z^2\), \(s=z^{-2\ell}w\) and \(N=16\delta\). Then
\(P=z^{-N}(R_0^8+O(z))\) and \([P,Q]_{z,w}=2cz^{5-2\ell}\). Over \(K(w)\) make the
formal change \[
 v=z\left(\frac{z^N P}{R_0^8}\right)^{-1/N}=z+O(z^2).
\] The binomial expansion is taken at 1. Now \(P=R_0^8 v^{-N}\) and the bracket in
\((v,w)\) is \(2cz^{5-2\ell}z_v\). Set \(J=N+6-2\ell\) and \(B=[v^J]Q\in K(w)\).
Comparing \(v^{5-2\ell}\) gives \[
               -NR_0^8 B'-8J R_0^7R_0' B=2c .
\] Consequently \(T=-NR_0^8B/(2c)\) satisfies \[
      T'+\lambda\frac{R_0'}{R_0}T=1,\qquad
              \lambda=\frac{3-\ell}{2\ell-1}.                        \tag{8}
\] Since \(2\ell\in\mathbb Z\) by (7) and \(\ell>1\), we have \(\ell\ge3/2\).
If \(\ell\ne3\), then \(-1/2<\lambda<1\) and \(\lambda\ne0\). A finite pole of order
\(k>0\) at either simple root would have leading multiplier \(\lambda-k\ne0\). Elsewhere
the derivative precludes a pole. Thus \(T\) is a polynomial vanishing at both roots. For
degree \(b\ge2\) the leading multiplier at infinity is \(b+2\lambda\ne0\), contradicting
(8).

It remains to exclude \(\ell=3\). The Laurent polynomial form \[
                        P\,dQ+ct^2s\,dt
\] is closed, hence equals \(dW+k\,dt/t\) for \(W\in K[t,t^{-1}][s]\) and \(k\in K\).
Indeed integrate the coefficient of \(ds\) in \(s\), then integrate the remaining
Laurent polynomial in \(t\) except for its residue. On every Puiseux branch of \(P=0\),
the coefficient of \(t^{-1}dt\) is therefore \(k\), since the derivative of a Puiseux
series has zero residue. In a local parameter with \(t=u^e\), the residue is \(ek\), so
comparing coefficients of \(dt/t\) divides the ordinary residue by \(e\). But \(t^3s\)
tends to either of the two roots of \(R_0\), and both occur by the root count of Section
4. This gives two distinct residues. We conclude that \(\ell=1/2\) or \(1\).

\Needspace{5\baselineskip}\subsection{6. A local length bound and the
contradiction}\label{a-local-length-bound-and-the-contradiction}

\noindent\textbf{Lemma 3.} Let \(U,V\in K[[z]][w]\) satisfy \([U,V]_{z,w}=z^b\) times a unit of
\(K[[z]]\), with \(b\) a nonnegative integer. Suppose their reductions \(F,G\) have
degrees \(pm,qm\), with \(p,q\ge2\) and \(m\ge1\). If \(H=G^p-F^q\ne0\) and
\(\deg H<pqm\), then on the \(pm-1\) bounded roots \(w_i\) of \(U_w\) we have \[
    \sum_i \operatorname{ord}_z V_w(z,w_i)
         \le b\big(\deg H-(pq-p-q)m-1\big).                           \tag{9}
\] For \((p,q)=(2,3)\) and \(\deg H\le2m\), the bound is at most \(b(m-1)\).

\noindent\textbf{Proof.} For the square and cube, compare {[}12, Section 6.3{]}. The identity \[
         G^{p-1}(pFG'-qF'G)=FH'-qF'H
\] has nonzero right side of degree \(pm+\deg H-1\), since \(\deg H\ne pqm\).
Subtracting \((p-1)qm\) gives the degree of \(pFG'-qF'G\). In particular \[
                 \deg\gcd(F',G')\le\deg H-(pq-p-q)m-1 .
\]

Let \(W\) be the monic product of \(w-w_i\) over the bounded roots. The set with
multiplicities is invariant under Puiseux conjugation, so \(W\in K[[z]][w]\) and it
divides \(U_w\) there by monic division. Its reduction is proportional to \(F'\) by the
root count in Section 4.

Multiplication by \(V_w\) on the free \(K[[z]]\)-module \(K[[z]][w]/(W)\) has
determinant \(\prod_i V_w(z,w_i)\). Indeed one may compute the determinant on each local
factor after passing to the Puiseux field, with a root of multiplicity \(k\)
contributing \(V_w(z,w_i)^k\). The bracket identity gives \(U_z V_w=z^b\) times a unit
modulo \(W\), so \(z^b\) kills the cokernel. Modulo \(z\) that cokernel has dimension
\(\deg\gcd(F',G')\). This dimension counts the Smith factors of positive order, each of
which has order at most \(b\). Their orders sum to the left side of (9). \(\square\)

\Needspace{5\baselineskip}\subsubsection{\texorpdfstring{The scale
\(\ell=1/2\)}{The scale \textbackslash ell=1/2}}\label{the-scale-ell12}

Set \(t=z^2\), \(s=w/z\) and write \(U,V\) for the transformed \(P,Q\). They have
bracket \(2cz^4\) and reductions \(F,G\) of degrees 16 and 24. By (5) and (7) the
reduction of \(C\) has degree 14. Adding \(2aF\) gives \(G^2-F^3\) of degree 14 or 16.
All fifteen critical roots are bounded in \(w\). Since \(Q_s=zV_w\), (2) and Lemma 3
with \(m=8\) give \[
                    2M\le 2\cdot184+15+4\cdot7=411 .
\] This contradicts (6).

\Needspace{5\baselineskip}\subsubsection{\texorpdfstring{The scale
\(\ell=1\)}{The scale \textbackslash ell=1}}\label{the-scale-ell1}

Write \(r=ts\). The reductions of \(t^8P,t^{12}Q,t^7C\) in \((t,r)\) are
\(R_0^8,R_0^{12},\gamma R_0^7\), respectively. Fix either simple root \(r_0\) of
\(R_0\). We claim that all three of \(P,Q,C\) are regular in \(t\) under \(s=r_0/t+w\),
with reductions of degrees \(8,12,7\).

For each \((R,n)\) in (7) expand \(t^nR(t,r/t)\) in powers \(t^i(r-r_0)^j\). Its
reduction has order \(n\) at \(r_0\). Under \(r=r_0+t^\beta w\) the weight \(n\beta\) is
minimal for small positive \(\beta\). If any exponent \(j<n\) occurs, the first tie is
the minimum of \(i/(n-j)\) over all such terms in all three expansions.

Suppose this minimum is less than 1. At the tie each \(R\) has leading term
\(t^{-n(1-\beta)}R_*(w)\) with \(\deg R_*=n\). The coefficient of \(w^{n-1}\) vanishes,
since it would require \(i=\beta\). In \((t,w)\) the brackets are \(ct^{1+\beta}\) and
\(2ct^{1+\beta}Q\), with orders strictly above \(-1-20(1-\beta)\) and
\(-1-15(1-\beta)\), respectively. As in Section 5, \[
                  Q_*^2\propto P_*^3,\qquad C_*^8\propto P_*^7 .
\] Then \(P_*\) is the eighth power of a linear polynomial, and its coefficient of
\(w^7\) vanishes. Hence \(P_*,Q_*,C_*\) are monomials, contrary to a tie. Every exponent
therefore satisfies \(i+j\ge n\). This proves the claim by taking \(\beta=1\).

In each of these two charts \([P,Q]_{t,w}=ct^2\) and \(\partial_w=\partial_s\). For the
reductions \(F,G\), the degree of \(G^2-F^3\) is 7 or 8. By Lemma 3 with \(m=4\) each
chart accounts for seven critical roots and a total order of \(Q_s\) of at most six. The
two groups are disjoint because \(ts\) has distinct limits.

One root remains. The derivative of \((r^2-d)^8\) has a simple zero at \(r=0\), lifting
to a critical point of \(t^8P(t,r/t)\) in \(r\). The value of \(P\) there has order
\(-8\), so its derivative has order \(-9\). Thus \(Q_s\) has order 11 by (2). Summing
gives \[
                  M\le184+2\cdot6+11=207<209 .
\] This contradicts (6) and proves Theorem 1. \(\square\)

\Needspace{5\baselineskip}\subsection{7. The second Laurent obstruction}\label{the-second-laurent-obstruction}

In this chart the leading coefficients in \(s\) can vanish away from the origin. We
first remove all poles at the origin by a translation. There will then be two finite
points at which the resultant may vanish.

\noindent\textbf{Proposition 4.} There are no \(P,Q\in K[t,t^{-1}][s]\) with \([P,Q]=ct\),
\(c\ne0\), satisfying the following conditions.

\begin{enumerate}
\def\labelenumi{\arabic{enumi}.}
\tightlist
\item
  The \(s\)-degrees are \(18,27\), respectively, and \(U=[s^{18}]P\in K[t]\) with
  \(U(0)\ne0\).
\item
  The largest \(t\)-exponents are \(6,9\), respectively, and \[
    [t^6]P=A^2,\qquad [t^9]Q=A^3,\qquad
    A=s^8(s-\xi),\quad \xi\ne0 .
  \]
\end{enumerate}

\noindent\textbf{Proof.} Repeat Section 2. The bracket \([P,C]=2ctQ\) forces \(d=\deg_t C\ge5\).
For \(d>5\) we get \(3AD'-dA'D=0\), where \(D=[t^d]C\). Thus \(3\mid d\) by the simple
root. Since \(d<18\), the same four operations apply, now at \(15,12,9,6\) respectively.
At \(d=5\), \[
         C=Q^2-P^3-2aP,\qquad 3AD'-5A'D=cA^2 .
\] The orders of \(D\) at the two roots are 9 and 2. Comparison at infinity gives
\(\deg D=15\).

Set \(b=\deg_s C\ge15\), \(L=[s^b]C\), \(U=[s^{18}]P\). The top bracket coefficient
gives \(bU'L-18UL'=0\), hence \(L^{18}\propto U^b\). The relation excludes a pole of
\(L\) at zero. As \(\deg U=6\) and \(\deg L\le5\), we get \(b=15\). Now
\(L^6\propto U^5\) and thus \(U\) is a sixth power of a monic linear polynomial. The top
\(s\)-coefficient in \([P,Q]\) likewise gives \(([s^{27}]Q)^2=U^3\). Writing
\(x=t-\lambda\), we have \[
           U=x^6,\qquad [s^{27}]Q=x^9,\qquad L=\gamma x^5 ,
\] where \(\lambda\ne0\) by \(U(0)\ne0\).

\Needspace{5\baselineskip}\subsubsection{An auxiliary polynomial of degree
40}\label{an-auxiliary-polynomial-of-degree-40}

Start with \(\kappa=0\) in \[
 E=C^3-\gamma^3PQ-\kappa CQ,\qquad
 \frac{[P,E]}{ct}=6C^2Q-\gamma^3P-\kappa(2Q^2+C).
\] The terms of degree 45 in \(s\) cancel in \(E\). The right side has degree 57 with
leading coefficient \(6\gamma^2 x^{19}\), so \(d=\deg_s E\ge40\). Write \(J=[s^d]E\). If
\(d>40\), the coefficient at degree \(d+17\) gives \(dJ-3xJ'=0\). Hence \(3\mid d\) by
the order at \(x=0\). The only possibility is 42, and then \(J\propto x^{14}\). As
\([s^{42}]CQ=\gamma x^{14}\), a suitable \(\kappa\) cancels this term. The bracket still
has degree 57, whence \(d=40\). Now \[
 40J-3xJ'=c\gamma^2 t x^{14},\qquad
 J=-\frac{c\gamma^2}{10}x^{14}(2t+3\lambda).                      \tag{10}
\] The expression satisfies the equation, and the homogeneous equation admits no nonzero
rational solution. In particular \(J(0)=-3c\gamma^2\lambda^{15}/10\ne0\).

Replace \(s\) by \(s+u(t)\), where \(u\) is the sum of the strictly negative terms in
the expansion at zero of \(-[s^{17}]P/(18U)\). This finite Laurent polynomial makes
\([s^{17}]P\) regular at zero, adds no pole elsewhere and is \(O(t^{-1})\) at infinity.
The leading coefficients in \(s\) of \(P,Q,C,E\) remain units at zero. All bracket
identities and the leading rows in \(t\) of \(P,Q,C\) are preserved.

Suppose a pole remains. Take the least \(\sigma>0\) for which \[
     t^{n\sigma} R(t,t^{-\sigma}w),\qquad
     (R,n)=(P,18),(Q,27),(C,15),(E,40),
\] are integral at zero. This is the largest ratio of the pole order of a coefficient to
its drop in \(s\)-degree. Some reduction \(R_*\) has a term below degree \(n\). In the
variables \((t,w)\) the candidate lowest order of the bracket with \(P\) is
\(-1-(18+n)\sigma\). For \(Q,C,E\) the right sides have orders
\(1-\sigma,1-28\sigma,1-58\sigma\), respectively, by the displayed identities and the
extra factor \(t^{-\sigma}\) from the change of variables. In each case the candidate
term vanishes. Hence \[
        18P_*R_*'-nP_*'R_*=0,\qquad R_*^{18}\propto P_*^n.
\] For a root of \(P_*\) of multiplicity \(m\), the choices \(n=27,40\) give
\(18\mid27m\) and \(18\mid40m\). Together these imply \(18\mid m\). Thus \(P_*\) has
only one root. Its coefficient of \(w^{17}\) vanishes by the translation, so the root is
zero. All four reductions are monomials, a contradiction. We now have polynomials in
\(t,s\).

\Needspace{5\baselineskip}\subsubsection{The scale at the eightfold root}\label{the-scale-at-the-eightfold-root}

We obtain the required scale directly from the Laurent hypotheses. Set \(s=t^{-p}w\) and
increase \(p\) from zero to \(1/3\). Before the first tie the largest \(t\)-exponents in
\(P,Q,C\) are \(2D_p,3D_p,E_p\) with \[
                D_p=3-8p,\qquad E_p=5-9p .
\] Their coefficients are monomials of degrees \(16,24,9\) by the orders at zero of
\(A,D\). At a first tie with \(0<p<1/3\) we have \(6D_p>E_p>D_p>0\). As in Section 3 the
leading polynomials are \(B^2,B^3,H\), of degrees \(16,24,9\). Since
\(2D_p+E_p-1=1-p+3D_p\), the second bracket gives \[
             D_p BH'-E_p B'H=cB^2 .
\] Every root of \(B\) of multiplicity \(m\) has order at least \(m+1\) in \(H\), so
\(B\) has just one root. The term of degree 15 in \(B^2\) would require an original
\(t\)-exponent \(6-p\), which is nonintegral. The root must therefore be zero and all
three polynomials are monomials, a contradiction.

At \(p=1/3\) the leading terms of \(P,Q\) are \(t^{2/3}F(w),tG(w)\) with degrees
\(16,24\) in \(w\). The first bracket now gives \((2/3)FG'-F'G=c\).

\Needspace{5\baselineskip}\subsubsection{The resultant}\label{the-resultant}

Outside \(0,\lambda\) the degrees in \(s\) are constant and \(P_s,Q_s\) cannot have a
common zero since \([P,Q]=ct\). At each place let \(s_i\) be the seventeen Puiseux roots
of \(P_s\), counted with multiplicity. The resultant has the form below with \(M,N\ge0\)
and \(156=6\cdot26\). \[
      \operatorname{Res}_s(P_s,Q_s)\propto t^{N}x^M
         \propto x^{156}\prod_{i=1}^{17} Q_s(t,s_i),\qquad
           Q_s(t,s_i)\frac{d}{dt}P(t,s_i)=ct .                      \tag{11}
\]

At infinity the fifteen bounded critical roots at the scale \(t^{-1/3}\) each give
growth \(4/3\) for \(Q_s\), since \(F'\) and \(G'\) have no common zero.

The other two critical roots lift the simple zeros \(8\xi/9\) and \(\xi\) of \(2AA'\)
away from zero. At the former, \(P\) has growth 6 and \(Q_s\) has growth \(-4\). At the
latter use \(f=t^{-6}P\), \(g=t^{-9}Q\). With \(h=1/t\) we have
\(g^2-f^3=2ah^{12}f+h^{13}D+O(h^{14})\). Applying the argument of Section 4 at orders
\(12,13\) gives \(\operatorname{ord}_h B\ge6\) for the lifted critical value of \(f\),
and then \[
                 \tfrac34 B_6^2+2a=0,\qquad
                 \tfrac32 B_6B_7+c/A'(\xi)=0 .
\] Here \((D/A^2)(\xi)=c/A'(\xi)\) follows from \(3AD'-5A'D=cA^2\). Hence \(B_7\ne0\)
and the corresponding \(Q_s\) has growth exactly 3. It follows that \[
                    M+N=156+15\cdot(4/3)-4+3=175 .                 \tag{12}
\] At \(t=0\) both leading \(s\)-coefficients are units. The reduction of \(C\) has
degree 15, hence the difference of the square and cube has degree 15 or 18. Lemma 3 with
\(m=9\) and bracket order one gives \(N\le8\).

\Needspace{5\baselineskip}\subsubsection{The second finite point}\label{the-second-finite-point}

Choose the least \(\beta\ge1/3\) making \[
     x^{n(3\beta-1)}R(\lambda+x,x^{-\beta}w),\qquad
      (R,n)=(P,6),(Q,9),(C,5)
\] integral at \(x=0\). If \(\beta=1/3\), put \(x=z^3\), \(s=w/z\). The bracket is
\(3cz(\lambda+z^3)\), the reductions have degrees \(18,27,15\), and \(Q_s=zQ_w\). Lemma
3 gives \(3M\le468+17+8=493\), so \(M\le164\).

Suppose \(\beta>1/3\). With \(\delta=3\beta-1\), the candidate bracket orders
\(-15\delta-1,-11\delta-1\) are strictly below the actual orders
\(-\beta,-\beta-9\delta\), respectively. The reductions are therefore
\(R_0^6,R_0^9,\gamma R_0^5\) for a monic cubic \(R_0\). At least one lower term occurs.
Put \(k=3-\operatorname{ord}_0 R_0\in\{1,2,3\}\). The lowest term of \(R_0^6\) comes
from an \(x\)-exponent \(6-6k\beta\ge0\). The first term below the top of \(R_0\) has
degree \(3-j\), \(1\le j\le k\), so \(R_0^6\) has a term of degree \(18-j\) and
\(j\beta\) is integral. As \(1\le j\beta\le k\beta\le1\), we obtain \(j=k\),
\(\beta=1/k\) and \(R_0=w^{3-k}(w^k-d)\), \(d\ne0\).

For \(k=1\) a Puiseux branch of \(P=0\) has \(xs\to d\). The closed polynomial form
\(P\,dQ+ct s\,dt\) is exact. Its restriction to this branch has nonzero residue
\(c\lambda d\), a contradiction. Hence \(k=2\).

Set \(x=z^2\), \(r=zs\). The reductions of \(z^nR(\lambda+z^2,r/z)\) are the indicated
powers of \(r(r^2-d)\). At each of the three simple roots \(r_0\), put \(r=r_0+zu\).
Then \(P,Q,C\) are regular with respective reduction degrees \(6,9,5\). To verify this,
repeat the first-tie argument of Section 6 with \(r=r_0+z^\eta u\), \(0<\eta<1\). The
bracket in \((z,u)\) is \(2c(\lambda+z^2)z^\eta\), and the other bracket is twice this
times \(Q\). The candidate orders \(-15(1-\eta)-1\) and \(-11(1-\eta)-1\) are strictly
lower. At a first tie the leading polynomials must be powers \(6,9,5\) of the same
linear factor, which the missing penultimate coefficients force to be a monomial.

Each center accounts for five critical roots. At \(r_0=0\) we have \(s=u\) and the
original bracket in \((t,s)\) is a unit, so \(Q_s\) has order zero on all five. At the
other two centers \(Q_s=Q_u\) and the bracket has order one in \(z\). For the reductions
\(F,G\) the degree of \(G^2-F^3\) is 5 or 6, since it equals the reduction of \(C\) plus
\(2aF\). Lemma 3 with \(m=3\) gives at most two per center in \(z\)-order, hence at most
one per center in \(x\)-order because \(x=z^2\). The last two critical roots lift the
two simple zeros of \(3r^2-d\) off \(R_0=0\). Their critical values have \(x\)-order
\(-3\), so \(Q_s\) has order 4 at each by (11). Hence \[
                    M\le156+2\cdot1+2\cdot4=166 .
\] In either case \(M+N\le174\), contradicting (12). \(\square\)

\Needspace{5\baselineskip}\subsection{8. From ordinary degrees to a
rectangle}\label{from-ordinary-degrees-to-a-rectangle}

We now prove the main theorem. Suppose \(p,q\) form a Keller pair of degrees \(72,108\)
over \(K\). We derive directly the part of the Newton polygon analysis needed here. For
comparison, see the standard pairs of {[}13, Definition 4.3{]} and the chains of {[}2,
Theorem 2.20{]}.

\Needspace{5\baselineskip}\subsubsection{The outputs cannot generate an affine
coordinate}\label{the-outputs-cannot-generate-an-affine-coordinate}

The highest forms \(p_0,q_0\) have zero bracket. By homogeneity \(q_0^2=\eta p_0^3\) for
some \(\eta\in K^\times\). Indeed, on putting \(Y=Xw\) the zero bracket gives a zero
derivative for the quotient \(q_0^2/p_0^3\). The kernel of evaluation at the two forms
is generated by \(v^2-\eta u^3\). Reduce modulo this binomial to \(A(u)+vB(u)\) and
compare ordinary degrees modulo 72.

Let \(B(u,v)\) be nonconstant, with top weight \(D\) for weights \(72,108\). Suppose the
binomial divides the part of weight \(D\) exactly \(j\) times. After \(j\) derivatives
in \(v\) that part evaluates nontrivially on \(p_0,q_0\), since the surviving factor
from the binomial is \(j!(2q_0)^j\). Thus \((\partial_v^j B)(p,q)\) has degree exactly
\(D-108j\). Since \([p,B(p,q)]=[p,q]B_v(p,q)\) and bracketing with \(p\) raises degree
by at most 70, \[
       \deg B(p,q)\ge D-178j\ge38j .
\] Here \(D\ge216j\), and if \(j=0\) the degree is \(D\ge72\). Hence
\(K[p,q]\ne K[X,Y]\). After any polynomial source automorphism neither output can be
affine linear. Otherwise put that output equal to \(X\) by an affine change. The other
output must be a nonzero scalar times \(Y\) plus a polynomial in \(X\), forcing
generation of the ring.

\Needspace{5\baselineskip}\subsubsection{An equation on a face}\label{an-equation-on-a-face}

\noindent\textbf{Lemma 5.} Suppose \(f\in K[w]\) is nonconstant, \(\alpha\) is positive rational
and \(H\in K(w)\) satisfies \[
             H'-\alpha(f'/f)H=1.                                  \tag{13}
\] Then \(H\) is a polynomial vanishing at every root of \(f\). At a root \(\beta\) of
multiplicity \(m\) we have \((1-\alpha m)H'(\beta)=1\). If \(\deg H>1\), then
\(\deg H=\alpha\deg f\).

\noindent\textbf{Proof.} At a pole of order \(k\) the leading multiplier on the left is
\(-k-\alpha m\), with \(m=0\) away from the roots. This excludes poles. The pole and
constant coefficients at each root now give the two root assertions. At infinity the
leading term for degree greater than one must cancel. \(\square\)

Write \(P,Q\) for our outputs after a source automorphism, \([P,Q]=c\ne0\). Let
\(X=z^u\), \(Y=z^vw\), with \(u>0\), \(v\ge0\) integers. If the leading term of \(P\) at
infinity is \(z^N f(w)\), \(N>0\), we obtain (13) with \(\alpha=(u+v)/N\). Indeed make
the formal change \[
 Z=z\left(\frac{P}{z^N f}\right)^{1/N}=z+O(1)
\] over \(K(w)\), using the binomial series at 1 and inverting at infinity. Then
\(P=Z^Nf\) and \([P,Q]_{Z,w}=cu z^{u+v-1}z_Z\). For \(B=[Z^{u+v-N}]Q\), taking the
coefficient at \(Z^{u+v-1}\) gives \[
 Nf B'-(u+v-N)f'B=cu .
\] Thus \(H=NfB/(cu)\) works.

\Needspace{5\baselineskip}\subsubsection{Choosing source coordinates}\label{choosing-source-coordinates}

Choose the degree of the first output as small as possible under source automorphisms of
this pair. Write \(d=\deg P\). In generic linear coordinates the top form gives \(f\) of
degree \(d\) at \((u,v)=(1,1)\). Lemma 5 bounds the number of distinct linear factors by
two.

If there is just one, arrange the top form to be proportional to \(X^d\). Increase
\(v/u\) from one to the first tie for the largest weight \(ui+vj\). Such a tie exists
since a univariate \(P\) of degree at least two cannot have constant nonzero bracket.
For \(v>u\) we have \(\alpha\deg f\le1+u/v<2\), so the face polynomial has just one
root. Its constant term is nonzero and it has the form \(c_0(w-\beta)^j\),
\(\beta\ne0\). Its top two terms imply \(v/u\) integral. The shear
\(Y\mapsto Y+\beta X^{v/u}\) cancels the pure term \(X^d\). Every remaining term on the
face has positive \(Y\)-degree and ordinary degree less than \(d\). Terms below the face
also have smaller ordinary degree. This contradicts the choice of \(P\).

Put the two factors at the axes, with top monomial \(X^U Y^V\) up to a scalar,
\(0<U\le V\). Equality is impossible by the root identity in Lemma 5 at \((1,1)\). If
some term had \(Y\)-exponent larger than \(V\), the first tie as \(v/u\) increases from
one would have both zero and a nonzero root. Again \(\alpha\deg f<2\) forbids this.
Interchanging \(X,Y\) gives the other bound. The support lies in the rectangle with
opposite vertices \((0,0),(U,V)\).

For every strictly positive weight this corner gives the unique leading monomial of
\(P\). The bracket of the leading forms vanishes since its expected weight is positive.
Distinct monomials in the leading form of \(Q\) contribute at distinct exponents, so
each is parallel to \((U,V)\). The farthest such exponent wins for every positive
weight. Letting the weights approach the axes gives a proportional rectangle for \(Q\).

Let \(M,N\ge1\) be the degrees of the inverse change of source coordinates. In each
rectangle the corner term has strictly greater degree after this substitution than any
other term. The ratio of the corners is therefore \(72:108=2:3\). By coprimality they
are \(2(a,b),3(a,b)\) with \[
                a,b\in\mathbb Z,\qquad 0<a<b,\qquad aM+bN=36 .     \tag{14}
\]

Finally at \((u,v)=(1,0)\) the face polynomial of \(P\) has degree \(V\) and
\(\alpha=1/U\). Some root has multiplicity greater than \(U\). If there is only one,
this follows from \(V>U\). Otherwise there are at most \(V/U\) roots by Lemma 5, and
each multiplicity differs from \(U\). Translate a root of multiplicity greater than
\(U\) to zero. This makes the least \(Y\)-exponent on the maximal \(X\)-face of \(P\)
greater than \(U\), without changing the rectangles.

\Needspace{5\baselineskip}\subsection{9. Following the leading monomials}\label{following-the-leading-monomials}

Allow the two outputs to lie in \(K[X^{1/L},X^{-1/L}][Y]\) for an integer \(L\ge1\). We
retain the ambient denominator \(L\) even if individual exponents simplify. Begin with
\(L=1\). For increasing \(r\) from zero maximize \(i-rj\) on the exponents of
\(X^iY^j\). We start just to the left of zero, where the two unique leading points are
\(2A,3A\) for \(A=(x,b)=(a/L,b)\) with \(0<x<b\). At each later stage the same
description holds on the open interval before a new tie.

Put \(W=x-rb\). The largest possible weight of the bracket is \(5W-(1-r)\). As long as
both monomials lead alone their bracket vanishes, so \(5W>1-r\). A tie must therefore
occur no later than \[
              r_*=\frac{5x-1}{5b-1}<1 .
\] At the first stage \(r_*>0\). At each transition the old strict inequality holds for
the new vertex at the transition slope.

\Needspace{5\baselineskip}\subsubsection{Termination and strict ties}\label{termination-and-strict-ties}

If the tie occurs at \(r_*\), the bracket of the two leading forms equals \(c\). At
least one has a term independent of \(Y\), since otherwise their bracket is divisible by
\(Y\). For its multiplier \(e=2\) or \(3\) the \(X\)-exponent of that term is \(eW\).
The necessary condition for termination is therefore \[
         \frac{e(Lb-a)}{5b-1}\in\mathbb Z_{>0}
         \quad\text{for some }e\in\{2,3\}.                         \tag{15}
\]

At an earlier tie, \(W>0\) and \(\nu=(1-r)/W\) lies strictly between 0 and 5. Put
\(w=X^rY\). The leading forms \(X^{2W}U(w), X^{3W}V(w)\) have zero bracket, so
\(2UV'=3U'V\). They are proportional to the square and cube of \(X^W F(w)\), for \(F\)
monic of degree \(b\) with at least two terms. This common factor is in the Laurent
ring. Indeed it is a scalar times the quotient of the two forms and its square is in the
ring, which is integrally closed.

Write \(D=\operatorname{den}(Lr)\), the denominator in lowest terms. The exponents of
\(w\) differ by multiples of \(D\), so we have \[
 F(w)=w^h f(w^D),\qquad f(0)\ne0,\qquad
 I=\deg f=(b-h)/D,\qquad C=L(W+rh)\in\mathbb Z_{>0}.
\] The opposite endpoint of the common face is \((C/L,h)\).

If \(F\) has a single distinct root \(\beta\), it is nonzero, and the penultimate term
forces \(D=1\). Substitute \(Y+\beta X^{-r}\) for \(Y\). The bracket is unchanged and
the same vertex leads again just beyond \(r\). Every earlier face is preserved because
each replacement of a factor \(Y\) lowers its weight at an earlier slope \(r_0\) by
\(r-r_0>0\). Such steps leave \(A,L\) fixed. There can be only finitely many in
succession, since \(Lr\) is integral and \(r\) increases strictly below one. We omit
these steps from the list of recorded faces.

\Needspace{5\baselineskip}\subsubsection{A recorded face}\label{a-recorded-face}

Record a strict tie when \(F\) has at least two distinct roots. We prove in Section 10
that \[
 \begin{gathered}
    q=\operatorname{den}\nu>1,\qquad q\mid a,\quad q\mid b,\quad
    q\mid I_{\rm prev}\ \text{if a previous face was recorded},    \\
    \text{no multiplicity equals }1/\nu,\qquad
    \text{some multiplicity exceeds }1/\nu .
 \end{gathered}                                                     \tag{16}
\] Here \(I_{\rm prev}\) refers to the preceding recorded face before its translation.
We describe how to continue, assuming these facts for the current and preceding faces.

The sign of \(C/L-h\) is the sign of \(1/\nu-h\), since \(C/L-h=W-(1-r)h\). Equality is
impossible. There are two possibilities.

\begin{itemize}
\tightlist
\item
  If \(C<Lh\), take the next corner \((C/L,h)\) with denominator \(L\). No translation
  is made.
\item
  If \(C>Lh\), call the step a \textbf{crossing}. Choose a nonzero root \(\beta\) of
  multiplicity \(g>1/\nu\) and substitute \(Y+\beta X^{-r}\) for \(Y\). We have
  \(h<1/\nu<g\le I\) since a nonzero root of \(F\) has the multiplicity of its image
  under \(w\mapsto w^D\) in \(f\). Use the new corner \((W+rg,g)\) with denominator
  \(LD\).
\end{itemize}

Indeed at the same slope the lowest powers of \(w\) in the two leading forms are now
\(2g,3g\), taking \(g=h\) in the first case. These powers lead just above \(r\). The new
abscissa is positive and less than \(g\), and the new weight at \(r\) is still \(W\).
Since \(g<b\), the height strictly decreases at every recorded face. This proves finite
termination. At \(r=0\) the choice at the end of Section 8 ensures \(h>a\) if there is a
tie. Thus the first crossing has \(r>0\). No omitted translation is possible while
\(L=1\).

\Needspace{5\baselineskip}\subsection{10. Why consecutive faces impose
divisibility}\label{why-consecutive-faces-impose-divisibility}

We prove (16) by comparing the same differential form in two directions. Fix the current
face \(r_1\) before its translation. Use the preceding recorded face \(r_0\) after its
translation, or a slightly smaller rational slope in the monomial interval if this is
the first recorded face. In the current coordinates the intervening one-root
translations have removed the corresponding ties and preserved the earlier face. The
monomial at \(2A\) leads alone throughout \(r_0<r<r_1\).

Scale \(P\) to have coefficient one at \(2A\), renaming the bracket constant \(c\). Put
\(W_i=x-r_i b\) and \(\nu=(1-r_1)/W_1\). At \(r_i\) write the leading form of \(P\) as
\(X^{2W_i}F_i(w)^2\) with \(w=X^{r_i}Y\). Normalize the coefficient of \(w^b\) in each
\(F_i\) to one. We have \(\operatorname{ord}_0 F_0=b\) and \(\deg F_1=b\). Consider \[
       \omega=Q P^{-\nu/2}\,dP,\qquad
       d\omega=-cP^{-\nu/2}\,dX\wedge dY .
\] Expand the power at the common vertex and denote by \((v_X,v_Y)\) the two constant
terms of \(\omega\) in the basis \(d\log X,d\log Y\). In the chart \(r_i\) write
\(\omega=B_i\,d\log X+E_i\,dw\) and \(C_i=[X^0]B_i\). We claim \[
        C_i\in F_i^{-\nu}K(w),\qquad [w^0]C_i=v_X-r_i v_Y.          \tag{17}
\]

\Needspace{5\baselineskip}\subsubsection{The two expansions}\label{the-two-expansions}

Write \(P=X^{2x}Y^{2b}(1+R)\). Each term of \(R\) has nonpositive weight at the two
boundary slopes and strictly negative weight in the interior. Choose a common fractional
lattice for the monomials, the slopes and the shift \(-\nu A\). For a fixed interior
rational weight only finitely many products in a binomial or logarithmic expansion can
have loss below a given bound. This defines the series coefficientwise and permits
logarithmic differentiation.

At the boundary \(r_0\) the terms of \(R\) of weight zero have strictly positive
\(w\)-exponents, and at \(r_1\) strictly negative ones. We thus expand at zero at the
first boundary and infinity at the second. At a fixed \(X\)-exponent only finitely many
factors of strictly negative boundary weight can occur. Summing the zero-weight factors
first replaces \(1+R\) at weight zero by \(w^{-2b}F_i^2\). Together with the vertex
power this gives \(F_i^{-\nu}\) times rational functions, because each further binomial
term divides by an integral power of \(F_i^2\). The shared vertex fixes the branch.
Finally \(d\log Y=d\log w-r_i\,d\log X\), and only a constant monomial in \(X,Y\) can be
constant in both \(X,w\). This proves (17).

\Needspace{5\baselineskip}\subsubsection{The nonzero constant term}\label{the-nonzero-constant-term}

In the logarithmic basis the largest weight in \(d\omega\) at \(r\) is \[
     1-r-\nu(x-rb)=(r-r_1)(\nu b-1),\qquad
                 \nu b-1=(b-x)/W_1>0 .
\] It is negative at \(r_0\) and zero at \(r_1\). In either chart
\(dX\wedge dY=X^{1-r_i}d\log X\wedge dw\). Comparing \(X^0\) in
\(X\partial_X E_i-\partial_w B_i\) with the coefficient in \(d\omega\) gives \[
                 C_0'=0,\qquad C_1'=cF_1^{-\nu}.
\] Hence \(H=F_1^\nu C_1/c\) is rational and satisfies (13) with \(f=F_1\),
\(\alpha=\nu\). Since \(F_1\) has at least two roots, \(\deg H=\nu b\) by Lemma 5. Thus
\(C_1(\infty)\ne0\). If \(\nu\) were integral, subtracting a suitable multiple of
\(F_1^\nu\) from \(H\) would give a solution of smaller degree, impossible by the same
lemma. Also, every multiplicity differs from \(1/\nu\). If all were smaller, their sum
would be strictly less than \((\deg H)/\nu=b\).

It remains to show that \(C_0\) is nonzero. Put \(U=\log(1+R)\) and let
\(\operatorname{CT}\) take the coefficient of the constant monomial in the logarithmic
basis. Exact differentials of one-forms have zero constant coefficient in this basis,
and \(U\,d\omega\) has strictly negative interior weight. Consequently \[
        \operatorname{CT}(dU\wedge\omega)
           =-\operatorname{CT}(U\,d\omega)=0 .
\] Using \(d\log P\wedge\omega=0\) we get \(xv_Y-bv_X=0\). Thus \((v_X,v_Y)\) is
parallel to \((x,b)\). Since \(C_0'=0\) in a characteristic-zero Puiseux field, (17)
gives \[
                    C_0=(W_0/W_1)C_1(\infty)\ne0 .
\] In particular both boundary constant terms are taken on the branch determined
by the common vertex. The support of \(\omega\) in the logarithmic basis lies in the lattice
\((1/L)\mathbb Z\times\mathbb Z\) shifted by \(-\nu A\). The nonzero constant vector
forces \(\nu A\) into that lattice, giving \(q\mid a,b\).

Finally (17) implies that \(F_0^\nu\) is rational, so every root multiplicity of \(F_0\)
is divisible by \(q\). If a preceding face was recorded, undo its angular translation.
The multiplicities are unchanged. Before that translation the nonzero roots occur in
orbits of size \(D_{\rm prev}\), with constant multiplicity on each orbit. Summing one
multiplicity per orbit gives \(I_{\rm prev}\). Thus \(q\mid I_{\rm prev}\), completing
(16). This last step does not require \(q\) to be coprime to the orbit size.

\Needspace{5\baselineskip}\subsection{11. The two possibilities by hand}\label{the-two-possibilities-by-hand}

We use only the necessary conditions of Sections 8--10. At each recorded face put \[
 r=\frac{u}{LD},\quad \gcd(u,D)=1,\qquad
 S=LD-u,\qquad T=Da-ub,\qquad \Delta=Lb-a .
\] Thus \(S,T,\Delta\) are positive integers and \(\nu=S/T\). In particular
\(T\mid Sa,Sb\) by the divisibility at the current vertex. The identities \[
 Sb=T+D\Delta,\qquad Sa=LT+u\Delta
\] give \(T\mid\Delta\). Write \(m=\Delta/T\). The opposite endpoint is \((C/L,h)\) with
\(C=a-uI\), \(h=b-DI\). Therefore \[
        C-Lh=SI-\Delta,\qquad T=D(C-Lh)+Sh .                     \tag{18}
\]

\Needspace{5\baselineskip}\subsubsection{A bound for later steps}\label{a-bound-for-later-steps}

The terminal condition requires \(\Delta/b\ge4/3\) since \((5b-1)/3\ge4b/3\). We show
that a chain reaching \[
             \Delta\le4,\qquad \Delta/b\le3/5                    \tag{19}
\] can never terminate. It suffices that (19) hold at one step. The ratio \(\Delta/b\) may increase at
later crossings. A step without a crossing replaces \((\Delta,b)\) by
\((\Delta-SI,b-DI)\), strictly decreasing both \(\Delta\) and the ratio since
\(Sb>D\Delta\).

At a crossing put \(n=C-Lh>0\). The new lattice denominator is \(LD\), and the new
height \(g\) satisfies \(g\le I\le b/D\). Thus \[
 \Delta'=Sg-T\le \Delta+n-T\le\Delta-(D-1),\qquad
 \frac{\Delta'}{g}\le S-\frac{DT}{b}
       =\frac{D\Delta-(D-1)T}{b}
       \le\frac{D(\Delta+1-D)}{b}.
\] Here \(T=Dn+Sh\ge D\), so positivity of \(\Delta'\) implies \(D\le\Delta\). For
\(D=1\) the ratio cannot grow. For \(D\ge2\) the integer \(\Delta\) drops, and the ratio
can increase by a factor at most \(3/2\) at \(\Delta=4\), \(4/3\) at \(\Delta=3\) and
\(1\) thereafter. From (19) the ratio never exceeds \((3/5)(3/2)(4/3)=6/5\). This proves
the assertion.

\Needspace{5\baselineskip}\subsubsection{The first crossing}\label{the-first-crossing}

There must be a crossing, since \(L=1\) gives \(\Delta/b<1\). Up to the first crossing
the coordinates are integral, \(a+b\le36\) and \(u\ge1\) at the crossing itself. Put
\(L=1\), \(d=D=u+S\) and \(n=C-h\ge1\). From (18), \[
 \begin{aligned}
 T&=dn+Sh,&
 I&=(n+h)m+\frac{n(um+1)}S,\\
 a&=n+h+uI,& b&=h+dI .
 \end{aligned}                                                    \tag{20}
\] In particular \(S\mid n(um+1)\). Apply the arithmetic-geometric mean inequality to
\(Sm\) and \(2u(um+1)/S\) after dropping terms involving \(h\). This gives \[
 36\ge 2h+n+(2u+S)I
     \ge n\left[1+\left(\sqrt{2um}+\sqrt{um+1}\right)^2\right].
\] For \(n=1,2,3,4\) the upper bounds on \(um\) are respectively \(5,2,1,1\). No larger
\(n\) is possible.

The new corner is \(((T+ug)/d,g)\) in denominator \(d\). If a further face is recorded,
the reduced denominator \(q'>1\) of the next \(\nu\) divides \(g,T+ug\) and, by adjacent
divisibility, \(I\). Hence \[
             q'\mid\gcd(g,T,I),\qquad q'\mid SI-mT=n .            \tag{21}
\] Single-root translations do not affect the test. In particular, if \(n=1\) then the
next tie after any omitted translations must be terminal.

\Needspace{5\baselineskip}\subsubsection{\texorpdfstring{Eliminating all cases with \(m=1\) or
\(n\ge2\)}{Eliminating all cases with m=1 or n\textbackslash ge2}}\label{eliminating-all-cases-with-m1-or-nge2}

First let \(m=1\). Then \(\Delta'=Sg-T\le n\) and \(g>T/S>n\), excluding immediate
termination. By (21), \(n=1\) is impossible. For \(n=2,3\) we have \(n\mid g\), so
\(g\ge2n\) and (19) applies. For \(n=4\) equality is necessary in the
arithmetic-geometric mean bound. Hence \(u=1\), \(S=2\), \(h=0\), \(T=12\) and \(I=8\).
Again \(\Delta'/g=2-12/g\le1/2\) and (19) applies.

If \(m>1\) and \(n\ge2\), only \(n=m=2\), \(u=1\) remains. Here \(S\mid6\) and (20)
gives \(h=0\), \(S=1,2,3\) under the sum bound.

\begin{itemize}
\tightlist
\item
  For \(S=3\) the point is \((8,24)\) with \(q=8\). It cannot be initial because
  \(8\nmid36\). A preceding face would have length \(I_{\rm prev}\ge8\) and force an
  initial sum at least \(32+8\).
\item
  For \(S=2\) we have \(T=6\), \(I=7\). Then \(\Delta'/g=2-6/g\le8/7\). A further face
  would require \(q'\) to divide both 2 and 7.
\item
  For \(S=1\) we have \(T=4\), \(I=10\) and \(\Delta'=g-4\). Termination is impossible
  and (21) requires \(g=6,8,10\). The first two satisfy (19).
\end{itemize}

For the last possibility reset the notation to the new vertex, with
\((\Delta,b,L)=(6,10,2)\). We need \(T\mid6\), \(10S=T+6D\), \(1\le D\le10\) and \(q>1\)
dividing \(\gcd(6,10)\). This gives \(q=2\) and \(T=2\) or \(6\). For \(T=2\) the
congruence gives \(D=3,8\), and for \(T=6\) it gives \(D=4,9\). The nonintegral ratios
leave \((D,S,T)=(4,3,6),(8,5,2)\). Neither permits a crossing since
\(I\le\lfloor10/D\rfloor\le h\) for all possible \(I\). The case \(D=4,I=2\) has
\(C=Lh\) and is forbidden. The steps without crossing give \((\Delta',b')=(3,6)\) or
\((1,2)\), both covered by (19).

\Needspace{5\baselineskip}\subsubsection{\texorpdfstring{Nine rows for
\(n=1\)}{Nine rows for n=1}}\label{nine-rows-for-n1}

We have \(m\ge2\), \(um\le5\), and \(S=1\) would give \(\Delta'<g\). For every divisor
\(S\ge2\) of \(um+1\) with \(\gcd(u,S)=1\), use (20) and the sum bound. The last column
tests \[
              T/S<g\le I,\qquad 5g-1\mid e(Sg-T),\quad e=2,3 .
\] For instance, with \((u,m,S,h)=(1,5,2,0)\) we get \(T=3\), \(I=8\). Only \(g=8\)
works, since \(3(2g-3)=5g-1\) then and \(2(2g-3)<5g-1\) throughout. \[
\begin{array}{cccc|rr|c|l}
 u&m&S&h&T&I&(a,b)&(e,g)\\\hline
 1&2&3&0&4&3 &(4,12)&-\\
 1&2&3&1&7&5 &(7,21)&(3,5)\\
 1&3&2&0&3&5 &(6,15)&-\\
 1&3&2&1&5&8 &(10,25)&-\\
 1&3&4&0&5&4 &(5,20)&(3,2),(2,3)\\
 1&4&5&0&6&5 &(6,30)&-\\
 2&2&5&0&7&3 &(7,21)&(3,2)\\
 1&5&2&0&3&8 &(9,24)&(3,8)\\
 1&5&3&0&4&7 &(8,28)&(2,7)
\end{array}
\]

\Needspace{5\baselineskip}\subsubsection{Recovering the initial corner}\label{recovering-the-initial-corner}

A preceding integral step increases the sum, read backwards, by
\((u_{\rm prev}+D_{\rm prev})I_{\rm prev}\) with \(q\mid I_{\rm prev}\). For a positive
slope this costs at least \(3q\). At slope zero it costs at least \(q\), and no earlier
recorded slope is possible.

\begin{itemize}
\tightlist
\item
  At \((7,21)\) both rows have \(q=7\). The only possible predecessor within the sum
  bound is \((7,28)\). Both points violate the initial degree equation since
  \(7\nmid36\).
\item
  At \((5,20)\) we have \(q=5\). The only possible predecessors are \((5,25),(5,30)\),
  and none of these three points satisfies the initial equation.
\item
  At \((9,24)\) we have \(q=3\). The point itself cannot solve \(9M+24N=36\) with
  \(M,N\ge1\). The only predecessor is \((9,27)\) via a vertical face of length three.
\item
  At \((8,28)\) the sum already equals 36.
\end{itemize}

Consequently the initial corner is \((8,28)\) or \((9,27)\), and only now can we infer
\(M=N=1\). This completes the reduction by hand.

\Needspace{5\baselineskip}\subsection{12. The two substitutions}\label{the-two-substitutions}

The first crossing is reached in the integral lattice, before any fractional
translation. Both leading forms are known at each preceding face. The two surviving
paths give \[
 \begin{array}{c|c|c|c|c}
 \text{initial corner}&\text{corner at crossing}&r&
       (C,h)&I=g\\\hline
 (8,28)&(8,28)&1/4&(1,0)&7\\
 (9,27)&(9,24)&1/3&(1,0)&8
 \end{array}
\] Write \(r=1/d\). In each row \(W=1\). Since \(g=I\) and \(h=0\), the monic common
face polynomial before translation is \((w^d-\xi)^I\) for some \(\xi\ne0\). We used the
translated vertex to test termination. We now return to the pair before that translation
and substitute \[
              X=t^d s,\qquad Y=t^{-1},\qquad
              [X,Y]_{t,s}=t^{d-2}.
\] As \(w^d=XY^d=s\), the common leading form becomes \(t^d s(s-\xi)^I\). After constant
rescaling the top \(t\)-rows are its square and cube with their powers of \(t\) removed.

\noindent\textbf{First case.} At \(d=4\) the transformed output with multiplier \(e\) has
\(s\)-degree \(8e\). At \(X\)-exponent \(8e\) the rectangle gives \(j\le28e\) for the
original \(Y\)-exponent, while the crossing face gives \(4(8e)-j\le4e\). Thus \(j=28e\)
and the leading coefficient in \(s\) is \(t^{4e}\). We have the hypotheses of Theorem 1
with \(A=s(s-\xi)^7\) and bracket proportional to \(t^2\), a contradiction.

\noindent\textbf{Second case.} At \(d=3\) the preceding vertical face has endpoints \((9e,27e)\)
and \((9e,24e)\) for each output. Consequently the coefficient of \(s^{9e}\) is a
polynomial in \(t\) of degree \(3e\) with nonzero constant term. The upper vertex alone
would give only the constant term. The crossing face gives largest \(t\)-exponent \(3e\)
and \(A=s(s-\xi)^8\). Replacing \(s\) by \(s+\xi\) puts the eightfold root at zero and
preserves the leading coefficients in \(s\). The bracket is proportional to \(t\).
Proposition 4 gives the second contradiction and proves the main theorem. \(\square\)

\noindent\textbf{Degree bound using {[}1{]}.} Theorem 2.1 of {[}1{]} leaves only \((72,108)\) and
its reverse below 125 for the larger degree of a plane counterexample. Combining that
theorem with the result just proved gives \[
                     \max(\deg p,\deg q)\ge125 .
\] Only this last deduction uses the exclusion of other degrees.

\Needspace{5\baselineskip}\subsection{13. Relation to other proofs}\label{relation-to-other-proofs}

The two corners in Section 12 agree with the lists of {[}1, Section 2{]} and {[}2,
Section 6{]}. Guccione, Guccione, Horruitiner and Valqui treated the \((9,27)\)
case in {[}1, Section 5{]}. Our argument derives the needed conditions on successive faces from the
bracket, including the divisibility in (16). Compare {[}2, Remark 2.24 and Definition
2.25{]}. The point of the calculation in Section 11 is that one can begin at the first
crossing and recover the possible initial corners afterwards. The Laurent hypotheses
then suffice in place of the special reductions {[}1, Propositions 4.1 and 4.3{]}.

Adachi {[}5, Section 1.2{]} discusses the scope of the computer-assisted exclusions
announced by Helali {[}6{]}, Santibáñez-Leal {[}7{]} and McCrary {[}8{]}. They concern
the two normal forms at \((8,28)\). In particular, the description of {[}7, version
0.38{]} reports a standard basis for Case 2 and single-prime chains of resultants with
proved degree bounds for Case 1.

There is a precise overlap with the structural argument of Strinz {[}9{]}. In the
coordinates of Section 4 with \(c=1\) and \(\xi=-1\), substituting \(D=2f_1\) into (4)
and dividing by \(s^6\) gives \[
      8s(s+1)f_1'-14(8s+7)f_1=s^8(s+1)^2.
\] This equation appears just before Lemma 2.2 in {[}9{]}. Its polynomial solution is unique since
the homogeneous equation would require order \(7/4\) at \(-1\). Strinz uses a valuation
and a classification of admissible germs. Guo {[}10{]} and SuperMind {[}11{]} describe
approaches involving a Belyi map of degree 21 and different certificates for the larger
support.

These comparisons concern the methods described by the authors. We have not audited all
their certificates. We claim no priority for excluding the degree pair or for using
derivative resultants. The argument here compares the orders of the same resultant at
different places. Theorem 1 allows arbitrary finite Laurent tails, Proposition 4 removes
poles by means of (10), and Lemma 3 supplies a local length bound for general degree
ratios.

\Needspace{5\baselineskip}\subsection{References}\small\setlength{\parindent}{0pt}\setlength{\parskip}{3pt}\label{references}

{[}1{]} J. A. Guccione, J. J. Guccione, R. Horruitiner and C. Valqui, \emph{Increasing
the degree of a possible counterexample to the Jacobian Conjecture from 100 to 108},
\href{https://arxiv.org/abs/2204.14178v1}{arXiv:2204.14178v1} (2022).

{[}2{]} J. A. Guccione, J. J. Guccione, R. Horruitiner and C. Valqui, \emph{Some
algorithms related to the Jacobian Conjecture},
\href{https://arxiv.org/abs/1708.07936v1}{arXiv:1708.07936v1} (2017).

{[}3{]} Y. Xu, \emph{Intersection numbers and split of minor roots},
\href{https://arxiv.org/abs/1604.07683v4}{arXiv:1604.07683v4} (2022).

{[}4{]} J. A. Guccione, J. J. Guccione, R. Horruitiner and C. Valqui, \emph{The Jacobian
Conjecture: approximate roots and intersection numbers},
\href{https://arxiv.org/abs/1708.09367v2}{arXiv:1708.09367v2} (2018).

{[}5{]} R. Adachi, \emph{Local models of Orevkov maps over the singular points of the
branch curve}, \href{https://hexagonmath.org/pdf/2612.01330v1}{Hexagon 2612.01330v1}
(2026).

{[}6{]} B. Helali, \emph{Exact computer-assisted exclusion of the (72, 108) frontier in
the two-dimensional Jacobian problem}, version 1.0.1,
\href{https://doi.org/10.5281/zenodo.21479814}{Zenodo 21479814} (2026).

{[}7{]} F. Santibáñez-Leal, \emph{Planar Keller maps after the counterexample:
weight-class exclusions, a chart atlas, and a conditional exclusion of the degree pair
(72, 108) by independent proofs of cases 1 and 2}, version 0.38,
\href{https://zenodo.org/records/24358296}{Zenodo 24358296} (2026).

{[}8{]} B. D. McCrary, \emph{Elimination of the GGHV normal forms at degree pair (72,
108), and local obstructions for Theorem R: a certified computational study in four
parts}, \href{https://zenodo.org/records/24646113}{Zenodo 24646113} (2026).

{[}9{]} Will Strinz, \emph{Exclusion of the (72,108) case of the plane Jacobian
conjecture}, revision 2 of 26 July 2026 (source revision 3b87d82),
\href{https://github.com/wstrinz/plane-jacobian-72-108/blob/main/d2/PROOF_72_108.md}{proof
manuscript} (2026).

{[}10{]} Z. Guo, \emph{Exclusion of the two surviving Newton configurations at the
(72,108) Jacobian frontier},
\href{https://github.com/Kakarottoooo/jacobian-2d-research/blob/main/PUBLIC_RELEASE_NOTES.md}{manuscript
and proof archive} (2026).

{[}11{]} SuperMind, \emph{The degree of a possible counterexample is at least 125},
\href{https://supermindai.github.io/Jacobian-Conjecture/papers/04-degree-125.html}{paper
IV and accompanying materials} (2026).

{[}12{]} F. Pakovich and A. K. Zvonkin, \emph{Davenport--Zannier polynomials over
\(\mathbb Q\)}, International Journal of Number Theory \textbf{14} (2018), 925--974,
\href{https://doi.org/10.1142/S1793042118500562}{doi:10.1142/S1793042118500562}.

{[}13{]} J. A. Guccione, J. J. Guccione and C. Valqui, \emph{On the shape of possible
counterexamples to the Jacobian Conjecture},
\href{https://arxiv.org/abs/1401.1784v3}{arXiv:1401.1784v3} (2016).

\noindent\textbf{Disclosure.} ChatGPT was used extensively to develop the mathematical
arguments, write and run verification code, check the arguments in separate
conversations, and draft and revise the manuscript.

\end{document}